\documentclass[11pt,a4paper,reqno]{amsart}
\usepackage[hmargin=28mm,top=29mm,bottom=28mm,headheight=14pt,headsep=8mm]{geometry}
\usepackage[T1]{fontenc}
\usepackage{lmodern}
\usepackage{amssymb,mathtools,microtype}
\usepackage{tikz}
\usetikzlibrary{arrows.meta,calc}
\usepackage{refcount}
\usepackage[unicode,hidelinks,bookmarksnumbered=true,bookmarksdepth=3]{hyperref}
\hypersetup{
  pdftitle={Density of tangent planes of closed minimal surfaces in three-manifolds},
  pdfsubject={Tangent planes for generic metrics on closed three-manifolds},
  pdfkeywords={minimal surfaces, Grassmann bundle, generic metrics, Gauss map, curvature concentration}
}

\newtheorem*{maintheorem}{Main Theorem}
\newtheorem{theorem}{Theorem}[section]
\newtheorem{proposition}[theorem]{Proposition}
\newtheorem{lemma}[theorem]{Lemma}
\numberwithin{equation}{section}
\newcommand{\R}{\mathbb R}
\newcommand{\Met}{\operatorname{Met}^{\infty}}
\newcommand{\M}{\mathcal M}
\newcommand{\ang}[1]{\langle #1\rangle}
\newcommand{\dv}{\operatorname{div}}
\newcommand{\tr}{\operatorname{tr}}
\newcommand{\Ric}{\operatorname{Ric}}
\newcommand{\Vol}{\operatorname{Vol}}
\newcommand{\supp}{\operatorname{supp}}

\allowdisplaybreaks[1]
\title[Density of tangent planes of minimal surfaces]%
  {\large Density of tangent planes of\\
   closed minimal surfaces in three-manifolds}
   \author{XIAOXIANG JIAO AND WENDUO ZOU}
\begin{document}
\begin{abstract}
Let $M$ be a closed smooth three-manifold. We prove that,
for a $C^\infty$-generic Riemannian metric on $M$, the set
of tangent planes to all closed embedded minimal surfaces
is dense in the Grassmann bundle of unoriented $2$-planes
over $M$. This strengthens the density theorem of Irie,
Marques and Neves \cite[Main Theorem]{IMN} in dimension
three, which asserts that the union of these surfaces is
dense in $M$.
\end{abstract}
\maketitle

\section{Introduction}

Let $M^{n+1}$ be a closed smooth manifold of dimension
$3\le n+1\le7$. Irie, Marques and Neves \cite{IMN} proved
that, for a $C^\infty$-generic Riemannian metric $g$ on $M$,
the union of all closed embedded minimal hypersurfaces is
dense in $M$.

Subsequently, Marques, Neves and Song \cite{MNS} established
a quantitative refinement of this result. They proved that,
for a $C^\infty$-generic Riemannian metric $g$ on $M$, there
exists a sequence $\{\Sigma_j\}_{j\in\mathbb N}$ of closed,
connected, smoothly embedded minimal hypersurfaces such that,
for every $f\in C^\infty(M)$,
\[
 \lim_{m\to\infty}
 \frac{\sum_{j=1}^m\int_{\Sigma_j}f\,dA_g}
      {\sum_{j=1}^m|\Sigma_j|_g}
 =
 \frac{1}{\Vol_g(M)}\int_M f\,dV_g.
\]

A natural question is whether, for a generic metric, one
can approximate both a prescribed point in $M$ and a
prescribed tangent plane at that point by closed embedded
minimal hypersurfaces. Equivalently, one may ask whether
the set of tangent planes to all closed embedded minimal
hypersurfaces is dense in the Grassmann bundle $G_n(M)$
of unoriented $n$-planes.

For certain metrics on the sphere, every prescribed tangent
plane can even be realized exactly. Ambrozio, Marques and
Neves \cite[Theorem~A]{AMN} constructed smooth Riemannian
metrics on $\mathbb S^{n+1}$ admitting Zoll families of
embedded minimal $n$-spheres. More precisely, for every
$(x,P)\in G_n(\mathbb S^{n+1})$, there exists a unique
member $\Sigma$ of the family satisfying $x\in\Sigma$
and $T_x\Sigma=P$.

More recently, De Rosa and Halavati \cite[Theorem~1.3]{DH}
obtained a related result in the anisotropic setting.
Their theorem implies that, on any closed connected
Riemannian manifold of dimension three through six, there
exists a sequence of closed embedded hypersurfaces whose
tangent planes are dense in the Grassmann bundle. These
hypersurfaces are stationary for a sequence of anisotropic
energies converging smoothly to the area functional.

\vspace{5pt}
In this paper, we give an affirmative answer to the above
question in dimension three.
Let $M$ be a closed smooth three-manifold. We denote by
$\Met(M)$ the space of smooth Riemannian metrics on $M$
endowed with the $C^\infty$ topology and by $\M_g$ the
collection of closed, connected, smoothly embedded minimal
surfaces in $(M,g)$. Our main theorem is as follows.

\pdfbookmark[2]{Main Theorem}{bm:main}
\begin{maintheorem}
Let $M$ be a closed smooth three-manifold.
There is a residual set $\mathcal G\subset\Met(M)$ such that for
every $g\in\mathcal G$ the tangent planes of closed embedded
minimal surfaces are dense in $G_2(M)$. In other words,
\begin{equation}\label{eq:main}
 K_g:=\overline{\bigcup_{\Sigma\in\M_g}
                  \{(x,T_x\Sigma):x\in\Sigma\}}
      =G_2(M).
\end{equation}
\end{maintheorem}

Equivalently, for every $g\in\mathcal G$ and every
$(x,P)\in G_2(M)$, there exist minimal surfaces
$\Sigma_j\in\M_g$ and points $x_j\in\Sigma_j$ such that
\[
 (x_j,T_{x_j}\Sigma_j)\longrightarrow(x,P)
 \quad\text{in }G_2(M).
\]

\subsection{Idea of the proof}

Our starting point is the observation that the direction of
a tangent plane can be detected by a height function. For
instance, in $\R^3$, the gradient of the height function $z$
on a surface $\Sigma$ vanishes precisely where the tangent
plane is horizontal. If the tangent planes of $\Sigma$ stay
uniformly away from the horizontal direction, then
$|\nabla_\Sigma z|\ge\delta$ for some $\delta>0$.
In particular, along any integral curve $\gamma$ of the unit
vector field $\nabla_\Sigma z/|\nabla_\Sigma z|$, we have
\[
 \frac{d}{dt}z(\gamma(t))
 =\left\langle \nabla_\Sigma z,
 \frac{\nabla_\Sigma z}{|\nabla_\Sigma z|}\right\rangle
 =|\nabla_\Sigma z|\ge\delta.
\]

\begin{figure}[htbp]
\centering
\begin{tikzpicture}[x=1cm,y=1cm,>=Latex,font=\small,
    line cap=round,line join=round]
\definecolor{wave}{RGB}{158,48,36}

\begin{scope}
  \foreach \j in {-6,...,6}{
    \ifodd\j
      \def\bandcolour{black!8}\def\bandsign{-}
    \else
      \def\bandcolour{wave!21}\def\bandsign{+}
    \fi
    \fill[\bandcolour] (-1.31,{(\j-.5)*.265}) rectangle
                       (1.31,{(\j+.5)*.265});
    \node[font=\scriptsize,inner sep=0pt]
        at (-1.52,{\j*.265}) {$\bandsign$};
  }
  \draw[->,thin] (-1.83,-1.72) -- (-1.83,1.84)
        node[above] {$z$};
  \draw[line width=.9pt] (-1.31,0) -- (1.40,0)
        node[right] {$\Sigma_1$};
  \draw[line width=.9pt] (0,-1.72) -- (0,1.84)
        node[above] {$\Sigma_2$};
\end{scope}

\begin{scope}[shift={(7.10,0)},x=4.12cm,y=1.32cm,
  declare function={
   amp(\t)=(1-.18*\t)*exp(-(\t)^4/(1-(\t)^4));
   osc(\t)=amp(\t)*cos(1170*\t);
  }]
  \foreach \j in {-6,...,6}{
    \ifodd\j
      \def\lobe{black!8}
    \else
      \def\lobe{wave!21}
    \fi
    \pgfmathsetmacro{\zl}{max(-.985,(2*\j-1)/13)}
    \pgfmathsetmacro{\zr}{min(.985,(2*\j+1)/13)}
    \fill[\lobe] (\zl,0)
        -- plot[domain=\zl:\zr,samples=24,variable=\t]
           (\t,{osc(\t)})
        -- (\zr,0) -- cycle;
  }
  \draw[->,black!70,thin] (-1.05,0) -- (1.075,0)
        node[right,black] {$z$};
  \draw[->,black!65,thin] (0,-1.22) -- (0,1.38);
  \node[below right,inner sep=1.6pt,font=\scriptsize]
        at (0,0) {$0$};
  \draw[line width=.65pt]
        plot[domain=-.985:.985,samples=111,variable=\t]
        (\t,{amp(\t)});
  \draw[wave,line width=.95pt]
        plot[domain=-.985:.985,samples=313,variable=\t]
        (\t,{osc(\t)});
  \draw[thin] (-.54,{amp(-.54)})
        -- (-.64,1.40) -- (-.70,1.40)
        node[left] {$a(z)$};
  \draw[wave,thin] (.46,{osc(.46)})
        -- (.54,-1.17) -- (.60,-1.17)
        node[right] {$a(z)\cos(kz)$};
\end{scope}
\end{tikzpicture}
\caption{The left panel illustrates the alternating signs of
$\cos(kz)$ in the $xz$-plane. On the horizontal plane
$\Sigma_1=\{z=0\}$, the cosine is identically one.
For the vertical plane $\Sigma_2=\{x=0\}$, the black and red
curves in the right panel represent
$a(z)=\int_\R\chi(0,y,z)\,dy$ and $a(z)\cos(kz)$, respectively.
By Fubini's theorem,
$\int_{\Sigma_2}\chi\cos(kz)\,dA
=\int_\R a(z)\cos(kz)\,dz$,
which is precisely the signed area between the red curve
and the horizontal axis. As $k$ increases, adjacent positive
and negative areas nearly cancel.}
\label{fig:cosine}
\end{figure}
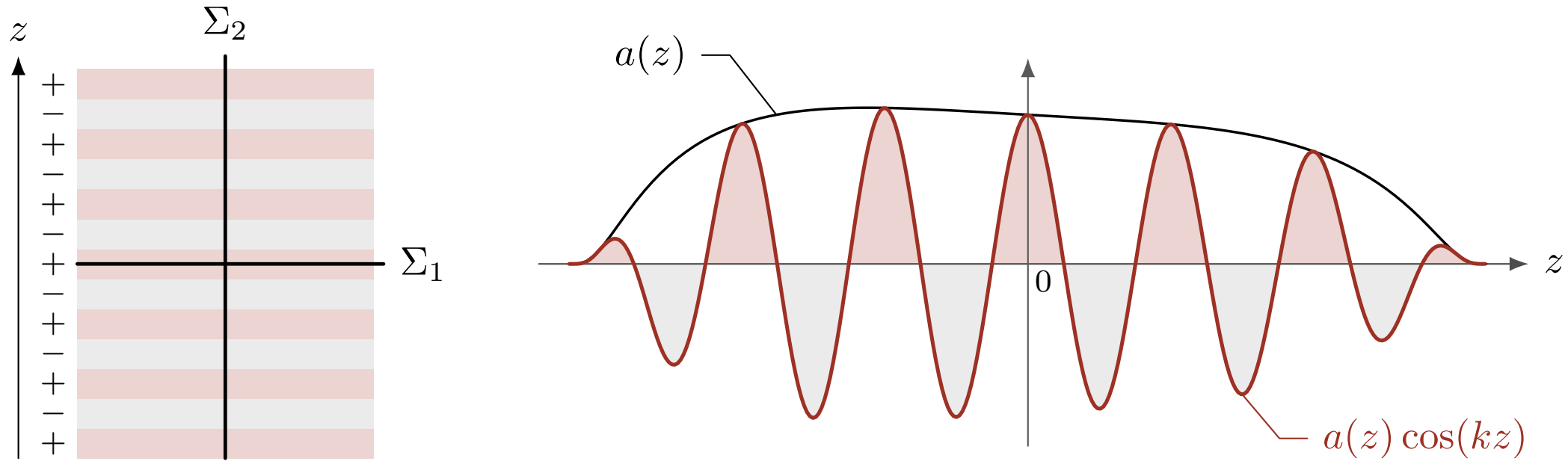

This suggests studying the integral over $\Sigma$ of a rapidly
oscillating function of the height. A natural choice is
$\cos(kz)$, which is constant on each horizontal plane but
oscillates increasingly rapidly along these integral curves
as $k\to\infty$. Geometrically, the surface crosses successive
horizontal layers on which $\cos(kz)$ takes opposite signs
(Figure~\ref{fig:cosine}). The resulting cancellation, made
precise by integration by parts, gives
\[
 \int_\Sigma\chi\cos(kz)\,dA\longrightarrow0
 \qquad\text{as }k\to\infty
\]
for every $\chi\in C_c^\infty(\Sigma)$.

We now return to our setting. Our first step is to show that, for a generic metric $g$,
if the set of tangent planes to all closed embedded minimal
surfaces in $(M,g)$ fails to be dense in $G_2(M)$, then
the second fundamental forms of these surfaces admit no
uniform bound. More precisely, if $(x,P)\notin K_g$, then
there exist $\Sigma_j\in\M_g$ and points $p_j\in\Sigma_j$
such that
\[
 p_j\longrightarrow x,\qquad
 |A_{\Sigma_j,g}(p_j)|\longrightarrow\infty
\]

To establish this result, we use the equidistribution theorem
of Marques, Neves and Song \cite{MNS}, which asserts that,
for a generic metric $g$ on $M$, there exists a sequence of
closed embedded minimal surfaces $\Sigma_j\in\M_g$ such that,
for every $f\in C^\infty(M)$,
\[
 \frac{\int_M f\,dV_g}{\Vol_g(M)}
 =\lim_{m\to\infty}
 \frac{\sum_{j=1}^m\int_{\Sigma_j}f\,dA_g}
      {\sum_{j=1}^m|\Sigma_j|_g}
 \le \sup_{\Sigma\in\M_g}
 \frac{\int_\Sigma f\,dA_g}{|\Sigma|_g}.
\]
In particular, the average of $f$ over $M$ cannot exceed
the supremum of its averages over closed embedded minimal
surfaces.

Suppose that $(x,P)\notin K_g$. Choose a local coordinate
function $\phi$ with $\ker d\phi_x=P$. Then
$|\nabla_\Sigma\phi|$ is uniformly bounded away from zero
near $x$ for every $\Sigma\in\M_g$. Motivated by the
Euclidean example above, we consider the test functions
$q_k=\chi\cos(k\phi)$, where $\chi$ is a smooth cutoff
function supported sufficiently close to $x$.
The cancellation between successive regions of opposite
signs gives
\[
 \int_\Sigma q_k\,dA_g\longrightarrow0
 \qquad\text{for each }\Sigma\in\M_g.
\]
However, since $\phi$ is a coordinate function, the same
oscillations also lead to cancellation in the ambient
manifold, giving
\[
 \int_M q_k\,dV_g\longrightarrow0.
\]
Thus the decay of the surface integrals alone yields no
contradiction to the equidistribution theorem.

\vspace{5pt}
To overcome this difficulty, we perturb the metric conformally
at the same frequency as the test function $q_k$, expanding
the metric where $q_k$ is positive and contracting it where
$q_k$ is negative. The perturbed metric can be chosen to satisfy the
equidistribution theorem of Marques, Neves and Song
\cite{MNS}. If the tangent planes of all closed embedded minimal surfaces
with respect to the perturbed metric continue to avoid a fixed
neighborhood of $(x,P)$ in $G_2(M)$ and the second fundamental
forms of these surfaces remain uniformly bounded near $x$, then, after a
suitable adjustment of $q_k$,  the integral of the resulting function over $M$, divided
by the total volume of $M$, converges to a strictly positive
number as $k\to\infty$.
On the other hand, its integrals over all closed embedded
minimal surfaces, divided by their respective areas,
admit a uniform upper bound tending to zero.
This contradicts the inequality derived above from the
equidistribution theorem of Marques, Neves and Song
\cite{MNS}.And thus 
shows that, for a generic metric $g$, if $(x,P)\notin K_g$,
then the second fundamental forms of closed embedded minimal
surfaces cannot be uniformly bounded in any neighborhood
of $x$.

\vspace{5pt}
Finally, blowing up the minimal surfaces $\Sigma_j$ at
suitably chosen points $p_j\in\Sigma_j$ with $p_j\to x$
and $|A_{\Sigma_j,g}(p_j)|\to\infty$, we obtain a complete
nonflat minimal surface in $\R^3$ whose tangent planes make
an angle bounded away from zero with a fixed plane
. Thus its Gauss map omits
two open spherical caps, contradicting Osserman's theorem
\cite{Osserman}.

\subsection{Notation and conventions}\label{sub:conventions}
Let $M^{n+1}$ be a closed smooth manifold of dimension $n+1\ge2$,
equipped with a smooth Riemannian metric $g$. We denote by
$\bar\nabla$ and $dV_g$ the Levi-Civita connection and the
volume measure of $(M,g)$, respectively.

\vspace{5pt}
For an immersed hypersurface $\Sigma^n$ in $(M,g)$, we denote
by $\nabla_\Sigma$ and $dA_g$ the Levi-Civita connection and
the area measure associated with the induced metric, respectively,
and write $|\Sigma|_g=\int_\Sigma dA_g$. We denote by $A$ and
$H$ the second fundamental form and the mean curvature of
$\Sigma$, respectively. The superscript $\top$ denotes the
orthogonal projection onto $T\Sigma$.

\vspace{5pt}
We write $G_n(M)$ for the Grassmann bundle of $M$ and $\M_g$
for the collection of closed, connected, smoothly embedded
minimal hypersurfaces in $(M,g)$. We denote by $K_g$ the closure
in $G_n(M)$ of the set of tangent planes to all hypersurfaces
in $\M_g$, that is,
\[
 K_g:=\overline{\bigcup_{\Sigma\in\M_g}
 \{(x,T_x\Sigma):x\in\Sigma\}}.
\]
In this paper,we call a minimal hypersurface is called nondegenerate if it admits
no nontrivial normal Jacobi field.

\vspace{10pt}
\medskip
\noindent\textbf{Acknowledgements.}
Supported by the National Natural Science Foundation of China
(Grant no.~12371055).
\vspace{10pt}
\section{Curvature blow-up of minimal hypersurfaces}\label{sec:gap}

\pdfbookmark[2]{Proposition \getrefnumber{prop:gap}. Curvature concentration}{bm:gap}
\begin{proposition}\label{prop:gap}
Let $M^{n+1}$ be a closed smooth manifold with $3\le n+1\le7$.
There is a residual set $\mathcal G_0\subset\Met(M)$
with the following property: If $g\in\mathcal G_0$ and $(x,P)\notin K_g$,
then for each open $U\ni x$ and $L>0$ there exist a nondegenerate
$\Sigma\in\M_g$ and $y\in\Sigma\cap U$ with
$|A_{\Sigma,g}(y)|>L$.
\end{proposition}
\begin{proof}[Proof of Proposition~\ref{prop:gap}]
Fix countable bases of nonempty open sets in $M$ and $G_n(M)$.
Consider all pairs of basis elements $U\subset M$ and
$\mathcal O\subset G_n(M)$ with $\pi(\mathcal O)\subset U$,
where $\pi(y,T)=y$.
For $L\in\mathbb N$, let $\mathcal D(U,\mathcal O,L)$ consist of
all metrics $g$ for which there exists a nondegenerate
$\Sigma\in\M_g$ satisfying at least one of the following conditions:
\[
\begin{alignedat}{2}
 \textup{(i)}\quad  & (y,T_y\Sigma)\in\mathcal O
    &\qquad& \text{for some } y\in\Sigma, \\[4pt]
 \textup{(ii)}\quad & |A_{\Sigma,g}(y)|>L
    && \text{for some } y\in\Sigma\cap U.
\end{alignedat}
\]
Let $g\in\mathcal D(U,\mathcal O,L)$ and let $\Sigma\in\M_g$
be a nondegenerate hypersurface satisfying one of the two
conditions above. Since $\Sigma$ is nondegenerate, the Inverse
Function Theorem implies that for every smooth metric $g'$
sufficiently close to $g$, there exists a unique nondegenerate
$\Sigma'\in\M_{g'}$ close to $\Sigma$. This follows, for instance,
from White's Structure Theorem \cite[Theorem 2.1]{W91}, since the
nondegeneracy of $\Sigma$ is equivalent to the invertibility of
$D\Pi(g,\Sigma)$, where $\Pi$ is the projection onto the space of
metrics as in \cite{W91}. Since $\Sigma'$ converges to $\Sigma$
in $C^2$ as $g'\to g$, and both $U$ and $\mathcal O$ are open,
the same condition holds for $\Sigma'$ provided $g'$ is sufficiently
close to $g$. Hence $\mathcal D(U,\mathcal O,L)$ is open in the
$C^\infty$ topology.

\vspace{6pt}
Suppose $\mathcal D(U,\mathcal O,L)$ is not dense. Choose a nonempty
open set $\mathcal W\subset\Met(M)$ disjoint from $\mathcal D(U,\mathcal O,L)$ and a metric $g_0\in\mathcal W$.Since $\mathcal W$ is open in the $C^\infty$ topology and
$g_0\in\mathcal W$, we may choose a sufficiently large integer
$K\ge4$ such that $\mathcal W$ contains a $C^K$ ball about
$g_0$ in $\Met(M)$.

\vspace{5pt} 
 Fix $(x_0,P_0)\in\mathcal O$ and choose a local coordinate
system $(x^1,\ldots,x^{n+1})$ centered at $x_0$ such that
$\ker dx^1_{x_0}=P_0$ and set $\phi=x^1$.
Choose a sufficiently small open neighborhood $B$ of $x_0$
such that $\overline B\subset U$ and $(y,\ker d\phi_y)\in\mathcal O$ for all $y\in\overline B$.
Since $(y,\ker d\phi_y)\in\mathcal O$ for every
$y\in\overline B$, we have
\[
 \pi^{-1}(\overline B)\setminus\mathcal O
 \subset\{(y,T)\in G_n(M):T\ne\ker d\phi_y,\ 
 y\in\overline B\}.
\]
It follows from the compactness of
$\pi^{-1}(\overline B)\setminus\mathcal O$ and the uniform
equivalence of metrics sufficiently close to $g_0$ in $C^0$
that there exists a constant $c_0>0$ such that
\begin{equation}\label{eq:gapangle}
 y\in B,\quad (y,T)\notin\mathcal O
 \quad\Longrightarrow\quad
 |d\phi(y)|_{T,b}
 :=\sup_{0\ne v\in T}\frac{|d\phi_y(v)|}{|v|_b}\ge c_0>0
\end{equation}
for all metrics $b$ sufficiently close to $g_0$ in $C^0$.

\vspace{7pt}

\vspace{5pt}
Fix a nonzero function $0\le\chi\in C_c^\infty(B)$.
For each positive integer $k$, set
\[
 u_k=k^{-K-1/2}\chi\cos(k\phi).
\]
Since $\chi$ is compactly supported in $B$, we extend
$u_k$ smoothly to $M$ by setting it equal to zero
on $M\setminus B$.

Intersecting the residual set in  \cite[Main Theorem, (1)]{MNS} with the residual set of bumpy metrics
given by White's bumpy metrics theorem
\cite[Theorem 2.1]{White}, we obtain a residual set
$\mathcal R\subset\Met(M)$.For each fixed $k$, the map $b\mapsto e^{2u_k}b$ is a
homeomorphism of $\Met(M)$ in the $C^\infty$ topology.
Since $\mathcal R$ is residual, we may choose a smooth
metric $b_k$ such that
\[
 \|b_k-g_0\|_{C^{K+3}}<\frac1k
 \qquad\text{and}\qquad
 e^{2u_k}b_k\in\mathcal R.
\]
We then define
\begin{equation}\label{eq:pert}
 h_k=e^{2u_k}b_k,\qquad
 f_k=e^{-nu_k}\chi\cos(k\phi),
\end{equation}
where $f_k$ is extended smoothly by zero outside $B$.
In particular, $h_k\in\mathcal R$ and $h_k=b_k$ on
$M\setminus B$.
Since $\|u_k\|_{C^K}\le Ck^{-1/2}$, we have
$h_k\to g_0$ in $C^K$.
Since $dA_{h_k}=e^{n u_k}dA_{b_k}$ and
$dV_{h_k}=e^{(n+1)u_k}dV_{b_k}$, we have
\begin{equation}\label{eq:twomeasures}
 \begin{aligned}
 f_k\,dA_{h_k}&=\chi\cos(k\phi)\,dA_{b_k},\\
 f_k\,dV_{h_k}&=\chi\cos(k\phi)e^{u_k}\,dV_{b_k}.
 \end{aligned}
\end{equation}

We first give an integration by parts estimate used in
Lemma~\ref{lem:surface}. 

\pdfbookmark[3]{Lemma \getrefnumber{lem:ibp}. Repeated integration by parts}{bm:ibp}
\begin{lemma}\label{lem:ibp}
Let $\phi=x^1$ on $B$ and take $b_k,h_k$
as in \eqref{eq:pert}. Suppose $\Sigma\in\M_{h_k}$ satisfies
$|\nabla_\Sigma\phi|\ge c_0$ on $\Sigma\cap B$ in the metric
induced by $b_k$. Set
\[
 X=\frac{\nabla_\Sigma\phi}{|\nabla_\Sigma\phi|^2},
 \qquad \mathcal T a=\dv_\Sigma(aX).
\]
For any positive integer $m$ and any
$a\in C_c^\infty(\Sigma\cap B,\mathbb R)$, we have
\[
 \left|\int_\Sigma a e^{\mathrm i k\phi}\,dA_{b_k}\right|
 \le k^{-m}\int_\Sigma|\mathcal T^m a|\,dA_{b_k}
 \le C k^{-m}|\Sigma|_{b_k},
\]
where
 $C=C\bigl(n,m,c_0,\|a\|_{C^m(\supp a)},
 \|\nabla_\Sigma\phi\|_{C^m(\supp a)}\bigr)$,
and both norms are taken with respect to the metric induced
on $\Sigma$ by $b_k$.
In particular,
\[
 \max\left\{
  \left|\int_\Sigma a\cos(k\phi)\,dA_{b_k}\right|,
  \left|\int_\Sigma a\sin(k\phi)\,dA_{b_k}\right|
 \right\}\le C k^{-m}|\Sigma|_{b_k}.
\]
\end{lemma}

\begin{proof}[Proof of Lemma~\ref{lem:ibp}]
As $X(\phi)=1$, $X(e^{\mathrm i k\phi})=\mathrm i k e^{\mathrm i k\phi}$.
Integrating by parts $m$ times gives
\begin{align*}
 \int_\Sigma a e^{\mathrm i k\phi}\,dA_{b_k}
 &=\frac{1}{\mathrm i k}\int_\Sigma a X(e^{\mathrm i k\phi})\,dA_{b_k}\\
 &=-\frac{1}{\mathrm i k}\int_\Sigma
        \mathcal T a\,e^{\mathrm i k\phi}\,dA_{b_k}\\
 &=\left(-\frac{1}{\mathrm i k}\right)^m\int_\Sigma
        \mathcal T^m a\,e^{\mathrm i k\phi}\,dA_{b_k}.
\end{align*}

Since $|\nabla_\Sigma\phi|\ge c_0$, it follows from the
definition of $X$, the identity
$\mathcal T a=X(a)+a\,\dv_\Sigma X$ and repeated applications
of the product and chain rules that
$\|\mathcal T^m a\|_\infty\le C$,
and the first estimate then follows immediately. By Euler's formula,
\[
 \int_\Sigma a e^{\mathrm i k\phi}\,dA_{b_k}
 =\int_\Sigma a\cos(k\phi)\,dA_{b_k}
   +\mathrm i\int_\Sigma a\sin(k\phi)\,dA_{b_k}.
\]
Taking real and imaginary parts gives the two remaining estimates.
\end{proof}

In all subsequent proofs, unless otherwise stated, $C$ denotes
a positive constant independent of $k$ and $\Sigma$, whose value
may change from line to line.
\pdfbookmark[3]{Lemma \getrefnumber{lem:volume}. The volume average}{bm:volume}
\begin{lemma}\label{lem:volume}
With the notations  in \eqref{eq:pert},
\[
 \lim_{k\to\infty} k^{K+1/2}
       \frac{\int_M f_k\,dV_{h_k}}{\Vol_{h_k}(M)}
 =\frac{\int_B\chi^2\,dV_{g_0}}{2\Vol_{g_0}(M)}>0 .
\]
\end{lemma}
\begin{proof}[Proof of Lemma~\ref{lem:volume}]
Expanding $e^{u_k}$ in \eqref{eq:twomeasures} and using
$2\cos^2(k\phi)=1+\cos(2k\phi)$, we obtain
\begin{align*}
 \int_M f_k\,dV_{h_k}
 &=\int_B\chi\cos(k\phi)\,dV_{b_k}
   +\frac{1}{2k^{K+1/2}}\int_B\chi^2\,dV_{b_k}\\
 &\quad+\frac{1}{2k^{K+1/2}}\int_B\chi^2\cos(2k\phi)\,dV_{b_k}
   +O(k^{-2K-1}).
\end{align*}
We estimate the first and third integrals on the right-hand side. For the first term, write
$dV_{b_k}=\rho_k\,dx$ in coordinates with $x^1=\phi$. Since $\chi\in C_c^\infty(B)$ and $b_k\to g_0$ in $C^{K+3}$,
the product $\chi\rho_k$ is compactly supported in $B$ and
uniformly bounded in $C^{K+1}$. Thus, integrating by parts
$K+1$ times in $x^1$, we obtain
\[
 \left|\int_B \chi\cos(k\phi)\,dV_{b_k}\right|
 \le k^{-K-1}\int_B
 \left|\partial_{x^1}^{K+1}(\chi\rho_k)\right|\,dx
 \le Ck^{-K-1}.
\]
Similarly, for the third term,
\[
 \left|\int_B\chi^2\cos(2k\phi)\,dV_{b_k}\right|\le C(2k)^{-K-1}.
\]
Thus $k^{K+1/2}\int_M f_k\,dV_{h_k}
=\tfrac12\int_B\chi^2\,dV_{b_k}+O(k^{-1/2})$.
The conclusion follows since $b_k,h_k\to g_0$ uniformly and $\chi\not\equiv0$.
\end{proof}

\pdfbookmark[3]{Lemma \getrefnumber{lem:surface}. The hypersurface average}{bm:surface}

\begin{lemma}\label{lem:surface}
For all sufficiently large $k$,
every $\Sigma\in\M_{h_k}$ satisfying
\[
 (y,T_y\Sigma)\notin\mathcal O
 \quad\text{for all }y\in\Sigma\cap B,
 \qquad
 |A_{\Sigma,h_k}|\le L
 \quad\text{on }\Sigma\cap U
\]
satisfies
\begin{equation}\label{eq:upper}
 \frac{1}{|\Sigma|_{h_k}}
 \int_\Sigma f_k\,dA_{h_k}
 \le Ck^{-K-1}.
\end{equation}
where $C$ depends only on $n$, $K$, $L$, $c_0$ and  $(M,g_0)$, $B$, $U$, $\phi$ and $\chi$, and
is independent of $k$ and $\Sigma$.
\end{lemma}
\begin{proof}[Proof of Lemma~\ref{lem:surface}]
Unless otherwise indicated, all geometric quantities in this
proof are computed with respect to $b_k$ and the metric it
induces on $\Sigma$. By hypothesis of the lemma, we can apply \eqref{eq:gapangle}
with $T=T_y\Sigma$ and $b=b_k$, we obtain
$|\nabla_\Sigma\phi|\ge c_0$ on $\Sigma\cap B$.

Since $\supp\chi\Subset U$, $h_k\to g_0$ in $C^1$ and
$|A_{\Sigma,h_k}|\le L$ on $\Sigma\cap U$, Smith's local
graph lemma \cite[Lemma 4.3, p.~840]{Smith} gives a uniform
radius $r>0$ such that, for every $p\in\Sigma\cap\supp\chi$,
a neighborhood of $p$ in $\Sigma$ can be represented in
suitable local coordinates as the graph of a function
\[
 z:B^n_{2r}\to\R,\qquad \|z\|_{C^2(B^n_{2r})}\le C.
\]
Since $h_k$ is uniformly bounded in $C^{K,1/4}$, repeated
interior Schauder estimates for the minimal graph equation
\cite[Theorem 6.2 and the proof of Theorem 6.17]{GT} yield
\[
 \|z\|_{C^{K+1,1/4}(B^n_r)}\le C.
\]
The second fundamental form $A=A_{\Sigma,b_k}$ involves at most two order
derivatives of $z$ and one order of $b_k$. Thus the uniform $C^{K+3}$ bound
on $b_k$ and the graph estimate above give
\begin{equation}\label{eq:gap-regularity}
 |\nabla_\Sigma^j A|_{b_k}\le C_j,\qquad 0\le j\le K-1,
 \qquad\text{near }\Sigma\cap\supp\chi .
\end{equation}
The radius $r$ and the constants $C$ and $C_j$ in the
above estimates depend only on the fixed data in the
statement of the lemma, with $C_j$ also depending on $j$.
In particular, they are independent of $p$, $k$ and $\Sigma$.

\vspace{6pt}
Let $\nu$ be a local $b_k$-unit normal to $\Sigma$.
We use $A$ to denote both the shape operator and the
corresponding scalar second fundamental form with respect
to $\nu$, given by
\[
 AY=\bar\nabla^{b_k}_Y\nu,\qquad
 A(Y,Z)=\ang{AY,Z}
\]
for tangent vector fields $Y$ and $Z$ on $\Sigma$.
Let $H=\tr_\Sigma A$ denote the mean curvature of $\Sigma$
in $(M,b_k)$ with respect to $\nu$.
Since $\Sigma$ is minimal with respect to the conformal metric
$h_k=e^{2u_k}b_k$, the mean curvature transformation formula gives
\[
 0=H_{\Sigma,h_k}=e^{-u_k}(H+n\,du_k(\nu)).
\]
Hence \eqref{eq:pert} yields
\begin{equation}\label{eq:onecut}
 H=\frac{n}{k^{K+1/2}}
 \big[k\chi\,d\phi(\nu)\sin(k\phi)
 -d\chi(\nu)\cos(k\phi)\big].
\end{equation}

For tangent vector fields $Y$ and $Z$ defined on the same
open subset of $\Sigma$ as $\nu$,
the Gauss formula
$\bar\nabla^{b_k}_Y Z=\nabla^\Sigma_Y Z-A(Y,Z)\nu$
gives
\[
 \nabla_\Sigma^2\phi(Y,Z)
 =\bar\nabla_{b_k}^2\phi(Y,Z)-d\phi(\nu)A(Y,Z).
\]
Taking the trace over $T\Sigma$, we obtain
\[
 \Delta_\Sigma\phi
 =\tr_{T\Sigma}\bar\nabla_{b_k}^2\phi-d\phi(\nu)H.
\]
Since
$Y(|\nabla_\Sigma\phi|^2)
=2\nabla_\Sigma^2\phi(Y,\nabla_\Sigma\phi)$,
applying the product rule and then substituting the preceding
formulas for $\Delta_\Sigma\phi$ and $\nabla_\Sigma^2\phi$,
we obtain
\begin{equation}\label{eq:divergence}
\begin{aligned}
 \dv_\Sigma\left(\frac{\chi\nabla_\Sigma\phi}
 {|\nabla_\Sigma\phi|^2}\right)
 &=\frac{d\chi(\nabla_\Sigma\phi)+\chi\Delta_\Sigma\phi}
 {|\nabla_\Sigma\phi|^2}
 -\frac{2\chi\,\nabla_\Sigma^2\phi(\nabla_\Sigma\phi,\nabla_\Sigma\phi)}
 {|\nabla_\Sigma\phi|^4}\\
 &=F-\frac{\chi\,d\phi(\nu)H}{|\nabla_\Sigma\phi|^2}
 +\frac{2\chi\,d\phi(\nu)A(\nabla_\Sigma\phi,\nabla_\Sigma\phi)}
 {|\nabla_\Sigma\phi|^4},
\end{aligned}
\end{equation}
where $F$ is given by
\[
 F=\frac{d\chi(\nabla_\Sigma\phi)+\chi\,\tr_{T\Sigma}\bar\nabla_{b_k}^2\phi}
          {|\nabla_\Sigma\phi|^2}
 -\frac{2\chi\,\bar\nabla_{b_k}^2\phi(\nabla_\Sigma\phi,\nabla_\Sigma\phi)}
          {|\nabla_\Sigma\phi|^4}.
\]
Substituting
\[
 A(\nabla_\Sigma\phi,\nabla_\Sigma\phi)
 =H|\nabla_\Sigma\phi|^2
   -\ang{(H\,\mathrm{Id}-A)\nabla_\Sigma\phi,\nabla_\Sigma\phi}
\]
into \eqref{eq:divergence} yields
\begin{equation}\label{eq:divheight}
 \begin{aligned}
 \dv_\Sigma\left(\frac{\chi\nabla_\Sigma\phi}{|\nabla_\Sigma\phi|^2}\right)
 &=F+\frac{\chi\,d\phi(\nu)H}{|\nabla_\Sigma\phi|^2}\\
 &\quad-\frac{2\chi\,d\phi(\nu)}{|\nabla_\Sigma\phi|^4}
    \ang{(H\,\mathrm{Id}-A)\nabla_\Sigma\phi,\nabla_\Sigma\phi}.
 \end{aligned}
\end{equation}

Set $I_k=\int_\Sigma f_k\,dA_{h_k}=\int_\Sigma\chi\cos(k\phi)\,dA_{b_k}$.
Since $\nabla_\Sigma\sin(k\phi)=k\cos(k\phi)\nabla_\Sigma\phi$,
integration by parts gives
\[
 I_k=-\frac1k\int_\Sigma \sin(k\phi)\,
   \dv_\Sigma\left(\frac{\chi\nabla_\Sigma\phi}{|\nabla_\Sigma\phi|^2}\right)dA_{b_k}.
\]
Substituting \eqref{eq:onecut} and \eqref{eq:divheight}, we have
\begin{equation}\label{eq:gap-identity}
 \begin{aligned}
 I_k
 &=-\frac{n}{k^{K+1/2}}\int_\Sigma
    \frac{\chi^2\,d\phi(\nu)^2}{|\nabla_\Sigma\phi|^2}
       \sin^2(k\phi)\,dA_{b_k}\\
 &\quad+\frac{n}{k^{K+3/2}}\int_\Sigma
    \frac{\chi\,d\chi(\nu)d\phi(\nu)}{|\nabla_\Sigma\phi|^2}
      \cos(k\phi)\sin(k\phi)\,dA_{b_k}\\
 &\quad-\frac1k\int_\Sigma F\sin(k\phi)\,dA_{b_k}\\
 &\quad+\frac2k\int_\Sigma\frac{\chi\,d\phi(\nu)}{|\nabla_\Sigma\phi|^4}
      \ang{(H\,\mathrm{Id}-A)\nabla_\Sigma\phi,\nabla_\Sigma\phi}
      \sin(k\phi)\,dA_{b_k}.
 \end{aligned}
\end{equation}
We now estimate the last two terms. Using $\nabla_\Sigma\cos(k\phi)=-k\sin(k\phi)\nabla_\Sigma\phi$
and integrating by parts again, we write the last term as
\begin{align*}
 &-\frac{2}{k^2}\int_\Sigma \frac{\chi\,d\phi(\nu)}{|\nabla_\Sigma\phi|^4}
   \ang{(H\,\mathrm{Id}-A)\nabla_\Sigma\phi,\nabla_\Sigma\cos(k\phi)}\,dA_{b_k}\\
 &\qquad=\frac{2}{k^2}\int_\Sigma R\cos(k\phi)\,dA_{b_k},\qquad
 R=\dv_\Sigma\left(\frac{\chi\,d\phi(\nu)}{|\nabla_\Sigma\phi|^4}
                   (H\,\mathrm{Id}-A)\nabla_\Sigma\phi\right).
\end{align*}

We now compute $R$,
\begin{equation}\label{eq:R-expansion}
\begin{aligned}
 R&=\ang{\nabla_\Sigma
 \left(\frac{\chi\,d\phi(\nu)}{|\nabla_\Sigma\phi|^4}\right),
 (H\,\mathrm{Id}-A)\nabla_\Sigma\phi}\\
 &\quad+\frac{\chi\,d\phi(\nu)}{|\nabla_\Sigma\phi|^4}
 \dv_\Sigma\big((H\,\mathrm{Id}-A)\nabla_\Sigma\phi\big).
\end{aligned}
\end{equation}

We now use the Codazzi equation to eliminate the derivatives
of $A$ in the second term of \eqref{eq:R-expansion}.
Let $Y$ and $Z$ be tangent vector fields on the open subset
of $\Sigma$ where $\nu$ is defined. With the curvature convention
\[
 \bar R(Y,Z)
 =[\bar\nabla^{b_k}_Y,\bar\nabla^{b_k}_Z]
 -\bar\nabla^{b_k}_{[Y,Z]},
\]
the Codazzi equation reads
\[
 (\nabla^\Sigma_Y A)Z-(\nabla^\Sigma_Z A)Y
 =(\bar R(Y,Z)\nu)^\top.
\]
Fix $p\in\Sigma\cap B$ and choose a local orthonormal frame
$\{e_1,\ldots,e_n\}$ on $\Sigma$ such that
$\nabla^\Sigma e_i(p)=0$ for all $i$.
All the following computations are carried out at $p$.
Taking $Y=e_i$ and $Z=\nabla_\Sigma\phi$ in the Codazzi
equation, taking the inner product with $e_i$ and summing
over $i$, we obtain
\begin{equation}\label{eq:codazzi-trace}
\begin{aligned}
 &\sum_i\ang{(\nabla^\Sigma_{e_i}A)\nabla_\Sigma\phi,e_i}
 -\sum_i\ang{(\nabla^\Sigma_{\nabla_\Sigma\phi}A)e_i,e_i}\\
 &\qquad=\sum_i\ang{\bar R(e_i,\nabla_\Sigma\phi)\nu,e_i}
 =\Ric_{b_k}(\nu,\nabla_\Sigma\phi).
\end{aligned}
\end{equation}
For the first sum on the left-hand side of
\eqref{eq:codazzi-trace}, we have
\begin{equation}\label{eq:codazzi-first}
\begin{aligned}
 \sum_i\ang{(\nabla^\Sigma_{e_i}A)\nabla_\Sigma\phi,e_i}
 &=\sum_i e_i\ang{A\nabla_\Sigma\phi,e_i}
   -\sum_i\ang{A\nabla^\Sigma_{e_i}\nabla_\Sigma\phi,e_i}\\
 &=\dv_\Sigma(A\nabla_\Sigma\phi)
   -\sum_{i,j}\ang{\nabla^\Sigma_{e_i}\nabla_\Sigma\phi,e_j}
    \ang{Ae_j,e_i}\\
 &=\dv_\Sigma(A\nabla_\Sigma\phi)
   -\sum_{i,j}A(e_i,e_j)\nabla_\Sigma^2\phi(e_i,e_j)\\
 &=\dv_\Sigma(A\nabla_\Sigma\phi)
   -\ang{A,\nabla_\Sigma^2\phi}.
\end{aligned}
\end{equation}
For the second sum, the choice of the frame gives
\begin{equation}\label{eq:codazzi-second}
 \sum_i\ang{(\nabla^\Sigma_{\nabla_\Sigma\phi}A)e_i,e_i}
 =\sum_i \nabla_\Sigma\phi\ang{Ae_i,e_i}
 =\nabla_\Sigma\phi(H).
\end{equation}
Substituting \eqref{eq:codazzi-first} and
\eqref{eq:codazzi-second} into \eqref{eq:codazzi-trace},
we obtain
\[
 \dv_\Sigma(A\nabla_\Sigma\phi)
 =\nabla_\Sigma\phi(H)+\ang{A,\nabla_\Sigma^2\phi}
 +\Ric_{b_k}(\nu,\nabla_\Sigma\phi).
\]
Consequently we obtain
\begin{align*}
 \dv_\Sigma\big((H\,\mathrm{Id}-A)\nabla_\Sigma\phi\big)
 &=\nabla_\Sigma\phi(H)+H\Delta_\Sigma\phi-\dv_\Sigma(A\nabla_\Sigma\phi)\\
 &=H\Delta_\Sigma\phi-\ang{A,\nabla_\Sigma^2\phi}
   -\Ric_{b_k}(\nu,\nabla_\Sigma\phi).
\end{align*}

Substituting this identity into \eqref{eq:R-expansion} yields
\begin{align*}
 R&=\ang{\nabla_\Sigma
 \left(\frac{\chi\,d\phi(\nu)}{|\nabla_\Sigma\phi|^4}\right),
 (H\,\mathrm{Id}-A)\nabla_\Sigma\phi}\\
 &\quad+\frac{\chi\,d\phi(\nu)}{|\nabla_\Sigma\phi|^4}
 \bigl(H\Delta_\Sigma\phi-\ang{A,\nabla_\Sigma^2\phi}
 -\Ric_{b_k}(\nu,\nabla_\Sigma\phi)\bigr).
\end{align*}
Although $\nu$ is chosen locally, both $F$ and $R$ are
invariant under $\nu\mapsto-\nu$ and hence are well defined
on $\Sigma\cap B$. Since both are supported in
$\Sigma\cap\supp\chi$, they extend smoothly by zero to
all of $\Sigma$. Moreover, the above computation shows
that $R$ depends on $A$ but not on its derivatives.

Recall that for each $p\in\Sigma\cap\supp\chi$, a neighborhood
of $p$ in $\Sigma$ can be represented in suitable local
coordinates as the graph of a function $z:B^n_{2r}\to\R$
satisfying $\|z\|_{C^{K+1,1/4}(B^n_r)}\le C$.
In these coordinates, $\nabla_\Sigma\phi$ and $F$ involve
at most first derivatives of $z$, while $R$ involves at most
second derivatives of $z$.
Since $b_k$ is uniformly bounded in $C^{K+3}$ and
$|\nabla_\Sigma\phi|\ge c_0$, the uniform $C^{K+1,1/4}$
bound on $z$ together with \eqref{eq:gap-regularity} yields
\[
 \|\nabla_\Sigma\phi\|_{C^K}+\|F\|_{C^K}
 +\|R\|_{C^{K-1}}\le C
 \quad\text{on }\Sigma\cap\supp\chi.
\]
Since the above bounds are independent of $k$ and $\Sigma$,
applying Lemma~\ref{lem:ibp} to $F$ with $m=K$ and
to $R$ with $m=K-1$, we obtain
\[
 \frac1k\left|\int_\Sigma F\sin(k\phi)\,dA_{b_k}\right|
 +\frac{2}{k^2}\left|\int_\Sigma R\cos(k\phi)\,dA_{b_k}\right|
 \le Ck^{-K-1}|\Sigma|_{b_k}.
\]
The first term on the right-hand side of
\eqref{eq:gap-identity} is nonpositive.
Since $|\nabla_\Sigma\phi|\ge c_0$, the absolute value
of the second term is bounded by
$Ck^{-K-3/2}|\Sigma|_{b_k}$.
In both estimates, $C$ depends only on the fixed data
in the statement of the lemma and is independent of
$k$ and $\Sigma$.

Combining these estimates with \eqref{eq:gap-identity}
and the uniform equivalence of $b_k$ and $h_k$, we obtain
\[
 \int_\Sigma f_k\,dA_{h_k}
 =I_k\le Ck^{-K-1}|\Sigma|_{b_k}
 \le Ck^{-K-1}|\Sigma|_{h_k},
\]
\end{proof}

Since $h_k\to g_0$ in $C^K$, we have $h_k\in\mathcal W$
for all sufficiently large $k$. Moreover, by the choice
of $\mathcal R$, every
$\Sigma\in\M_{h_k}$ is nondegenerate.
Since $\mathcal W\cap\mathcal D(U,\mathcal O,L)=\emptyset$,
neither of the two conditions in the definition of
$\mathcal D(U,\mathcal O,L)$ holds for $\Sigma$.
In particular,
\[
 (y,T_y\Sigma)\notin\mathcal O
 \quad\text{for all }y\in\Sigma\cap B,
 \qquad
 |A_{\Sigma,h_k}|\le L
 \quad\text{on }\Sigma\cap U.
\]
Thus Lemma~2.4 applies to every $\Sigma\in\M_{h_k}$.

On the other hand, by the choice of $\mathcal R$ and the
equidistribution theorem of Marques, Neves and Song
\cite[Main Theorem, (1)]{MNS}, for every $h\in\mathcal R$
there exists a sequence $\Sigma_j\in\M_h$ such that,
for every $f\in C^\infty(M)$,
\begin{equation}\label{eq:mns}
 \frac{\int_M f\,dV_h}{\Vol_h(M)}
 =\lim_{m\to\infty}
   \frac{\sum_{j=1}^m\int_{\Sigma_j}f\,dA_h}
        {\sum_{j=1}^m|\Sigma_j|_h}
 \le\sup_{\Sigma\in\M_h}
   \frac{\int_\Sigma f\,dA_h}{|\Sigma|_h}.
\end{equation}

Applying \eqref{eq:mns} with $h=h_k$ and $f=f_k$ and
using Lemma~2.4, we obtain
\[
 k^{K+1/2}\frac{\int_M f_k\,dV_{h_k}}{\Vol_{h_k}(M)}
 \le k^{K+1/2}\sup_{\Sigma\in\M_{h_k}}
 \frac{\int_\Sigma f_k\,dA_{h_k}}{|\Sigma|_{h_k}}
 \le Ck^{-1/2}.
\]
Letting $k\to\infty$ contradicts Lemma~2.3.
Hence $\mathcal D(U,\mathcal O,L)$ is dense.

We now set
\[
 \mathcal G_0
 =\bigcap_{(U,\mathcal O)}
  \bigcap_{L\in\mathbb N}\mathcal D(U,\mathcal O,L),
\]
where the first intersection is taken over all pairs of
basis elements $U$ and $\mathcal O$ with $\pi(\mathcal O)\subset U$.
Since each $\mathcal D(U,\mathcal O,L)$ is open and dense,
$\mathcal G_0$ is residual in $\Met(M)$.

Let $g\in\mathcal G_0$ and $(x,P)\notin K_g$.
Given any open neighborhood $V$ of $x$ and any $L>0$,
choose basis elements $U$ and $\mathcal O$ such that
\[
 x\in U\subset V,\qquad
 (x,P)\in\mathcal O\subset\pi^{-1}(U)\setminus K_g.
\]
Choose an integer $N>L$.
Since $g\in\mathcal D(U,\mathcal O,N)$ and
$\mathcal O\cap K_g=\emptyset$, condition~(i) in the definition of $\mathcal D(U,\mathcal O,L)$ cannot hold.
Thus there exist a nondegenerate $\Sigma\in\M_g$ and
$y\in\Sigma\cap U$ such that
\[
 |A_{\Sigma,g}(y)|>N>L.
\]
Since $U\subset V$, this completes the proof.
\end{proof}

\section{Blow-up limits and the density theorem}

We now study the blow-up limits of minimal hypersurfaces
near points of arbitrarily large curvature.

\begin{lemma}\label{lem:blowup}
Let $(M^{n+1},g)$ be a closed Riemannian manifold with
$n\ge2$. Suppose that $(x,P)\notin K_g$ and
\[
 \sup_{\substack{\Sigma\in\M_g\\ y\in\Sigma\cap U}}
 |A_{\Sigma,g}(y)|=\infty
 \qquad\text{for every open neighborhood }U\text{ of }x.
\]
Then there exists a complete, connected, two-sided, nonflat
minimal hypersurface $\Sigma_\infty$ immersed in $\R^{n+1}$
such that
\begin{equation}\label{eq:limit}
 |A_{\Sigma_\infty}|\le 2,\qquad
 \delta_0\le|\nabla_{\Sigma_\infty}x^1|\le 1
\end{equation}
for some constant $\delta_0>0$, where $x^1$ denotes the
first Euclidean coordinate.
\end{lemma}
\begin{proof}[Proof of Lemma~\ref{lem:blowup}]
Choose $g$-normal coordinates $(x^1,\ldots,x^{n+1})$
centered at $x$ such that $\ker dx^1_x=P$.
Since $(x,P)$ lies outside the closed set $K_g$,
the same compactness argument as in the proof of
\eqref{eq:gapangle} gives a sufficiently small $\rho>0$
and a constant $0<\delta_0\le1$ such that
\begin{equation}\label{eq:local-gradient}
 |\nabla_\Sigma x^1|_g(y)\ge\delta_0
 \qquad(y\in\Sigma\cap B_\rho^g(x),\ \Sigma\in\M_g).
\end{equation}
Using these coordinates, we identify $B_\rho^g(x)$ with
the Euclidean ball $B_\rho(0)\subset\R^{n+1}$.

Choose $t_j\downarrow0$ with $t_j<\rho$.
By the curvature assumption, for each $j$ there exist
$\Sigma_j\in\M_g$ and $q_j\in\Sigma_j\cap B_{t_j/2}(0)$
such that $t_j|A_{\Sigma_j}(q_j)|>2j$.
Let $p_j$ be a maximum point of
$(t_j-|y|)|A_{\Sigma_j}(y)|$ on
$\Sigma_j\cap\overline{B_{t_j}(0)}$.
Set $\lambda_j=|A_{\Sigma_j}(p_j)|$ and
$R_j=\lambda_j(t_j-|p_j|)/2$.
By the choice of $p_j$, we have
$2R_j\ge(t_j-|q_j|)|A_{\Sigma_j}(q_j)|>j$.
In particular, both $R_j$ and $\lambda_j$ tend to infinity.

\vspace{6pt}
Consider the rescaling
\[
 \Psi_j(z)=p_j+\frac{z}{\lambda_j},\qquad
 g_j=\lambda_j^2\Psi_j^*g,\qquad
 S_j=\Psi_j^{-1}(\Sigma_j)\cap B_{R_j}(0).
\]
Then $g_j\to g_{\mathrm{eucl}}$ in $C^\infty_{\mathrm{loc}}$.
Since $t_j-|\Psi_j(z)|\ge(t_j-|p_j|)/2$ for every
$z\in B_{R_j}(0)$, the maximizing property of $p_j$ gives
$|A_{S_j,g_j}(0)|=1$ and $|A_{S_j,g_j}|\le2$ on $S_j$.
Moreover, for $z\in S_j$ and $y=\Psi_j(z)$,
\eqref{eq:local-gradient} gives
\[
 \begin{aligned}
 |\nabla_{S_j}x^1|_{g_j}(z)
=|\nabla_{\Sigma_j}x^1|_g(y)\ge\delta_0.
 \end{aligned}
\]

\vspace{7pt}
Since each $S_j$ is properly embedded in $B_{R_j}(0)$,
it is two-sided by \cite[Lemma~C.1]{CKM}.
Since $R_j\to\infty$, the uniform curvature bound and
compactness consequence \cite[Theorem~1.2, $k=2$]{Smith}, together
with interior elliptic estimates, imply that a subsequence
of $(S_j,0)$ converges smoothly on compact subsets to a
complete, connected, two-sided minimal hypersurface
$(\Sigma_\infty,o)$ immersed in $\R^{n+1}$.
The preceding estimates passing to the limit yield \eqref{eq:limit} and
$|A_{\Sigma_\infty}(o)|=1$, so $\Sigma_\infty$ is nonflat.
\end{proof}

\medskip
\pdfbookmark[2]{Proof of the Main Theorem}{bm:main-proof}
\begin{proof}[Proof of the Main Theorem]
Take $\mathcal G=\mathcal G_0$ as in Proposition~\ref{prop:gap}.
Fix $g\in\mathcal G$ and suppose that $(x,P)\notin K_g$.
By Proposition~\ref{prop:gap}, we have
\[
 \sup_{\substack{\Sigma\in\M_g\\ y\in\Sigma\cap U}}
 |A_{\Sigma,g}(y)|=\infty
 \qquad\text{for every open neighborhood }U\text{ of }x.
\]
Hence Lemma~\ref{lem:blowup} with $n=2$ gives a complete,
connected, two-sided, nonflat minimal surface $\Sigma_\infty$
immersed in $\R^3$ satisfying \eqref{eq:limit}.

Let $\nu:\Sigma_\infty\to\mathbb S^2$ be the Gauss map
associated with a global unit normal and set $e_1=(1,0,0)$.
Since $\nabla_{\Sigma_\infty}x^1=e_1^\top$, it follows
from \eqref{eq:limit} that
\[
 \delta_0^2\le|\nabla_{\Sigma_\infty}x^1|^2
 =|e_1^\top|^2=1-\ang{\nu,e_1}^2.
\]
Thus the Gauss image $\nu(\Sigma_\infty)$ misses the two
open spherical caps
\[
 \bigl\{\xi\in\mathbb S^2:
 |\ang{\xi,e_1}|>\sqrt{1-\delta_0^2}\bigr\}.
\]
This contradicts Osserman's theorem \cite{Osserman},
which asserts that the Gauss image of a complete nonflat
minimal surface in $\R^3$ is dense in $\mathbb S^2$.
Therefore $K_g=G_2(M)$ for every $g\in\mathcal G$.
\end{proof}

\medskip
\noindent\textbf{AI Use Declaration.}
The author used ChatGPT to assist in drafting and revising parts of the proofs, improving the exposition, creating Figure~\ref{fig:cosine}
, and suggesting the factor \(k^{-K-1/2}\) in the test function \(u_k\). The author has independently verified all mathematical arguments and takes full responsibility for the manuscript.

\vspace{15pt}
\noindent
Xiaoxiang Jiao\\
School of Mathematical Sciences, University of Chinese Academy of Sciences\\
19A Yuquan Road, Beijing, 100049, China\\
E-mail: xxjiao@ucas.ac.cn

\vspace{1.5em} 

\noindent
Wenduo Zou\\
School of Mathematical Sciences, University of Chinese Academy of Sciences\\
19A Yuquan Road, Beijing, 100049, China\\
E-mail: zouwenduo23@mails.ucas.ac.cn
\end{document}